\documentclass[a4paper,12pt]{article}
\usepackage{amsmath, amssymb,amsxtra,amscd}
\usepackage{amsthm} 
\theoremstyle{plain} \newtheorem{theorem}{Theorem}[section]
\newtheorem{lemma}[theorem]{Lemma}
\newtheorem{corollary}[theorem]{Corollary}
\newtheorem{proposition}[theorem]{Proposition}
 \theoremstyle{definition}

\newtheorem{assumption}[theorem]{Assumption}
\def\r2n{\re^n\times (\re^n \setminus \{ 0\})}
\newcommand{\re}{\mathbb{R}}
\newcommand{\com}{\mathbb{C}}

\newcommand{\calS}{\mathcal{S}}

\newcommand{\calU}{\mathcal{U}}

\def\dbar{\mbox{\setbox0=\hbox{$d$}$d$\kern-.75\wd0\vbox{%
\hrule height.1ex width.80\wd0\kern1.2ex}}}
\title{
Construction of solutions to Schr\"odinger equations with quadratic potential 
via wave packet transform
}
\author{Keiichi Kato}
\date{}
\begin{document}
\maketitle
\abstract{
 In this paper, 
we construct solutions to Schr\"odinger equations 
with quadratic potential via wave packet transform.
R.~Feynman \cite{feynman-1} has given a construction of solutions via Lagrange mechanics which is so called Feynman path integral. While our construction isbsed on Hamilton mechanics.  
}
\section{Introduction}
In this paper, we construct solutions of the following initial value problem of the Schr\"odinger equations with quadratic perturbation 
via wave packet transform,
\begin{equation}
\begin{cases}
 i \partial_t u + \frac{1}{2}\triangle u -V(t,x)u = 0,  &(t,x) \in \re \times 
 \re^n, \\
u(0,x)  = u_0(x), & x \in \re^n,
\end{cases}
\label{LS}
\end{equation}
where $i = \sqrt{-1}$, $u:\re\times \re^n \rightarrow \com$, 
$\triangle = \sum_{j=1}^{n}\frac{\partial^2}{\partial x_j^2}$
and $V(t,x)$ is a real valued function.
\par
The construction of solutions by R.~Feynman \cite{feynman-1} in 1948 
which is so-called ``Feynman path integral''  is based on the Lagrange mechanics,  however Feynman's construction needs mathematical justification(\cite{k.ito-1}, \cite{nelson-1}, \cite{A-H-1},\cite{fujiwara-1},\cite{H-S-1}). 
While the construction in this paper is based on the Hamilton mechanics.
Rouphly speaking, our construction is the following: 
we transform the initial function in $\re^n$ to a function on the phase space $\re^{n}\times \re^n$ in $(x,\xi )$ by wave pocket transform, we make the function in the phase space evolute in time by Hamilton mechanics and we make the evoluted function transform back to the function in $x$ by the inverse wave pocket transform.    
\par
The potential $V(t,x)$ treated here is the following:
\begin{assumption}
 \label{ass-V}
$V(t,x)$ is a real valued function in $C^2 (\re\times \re^n)$ and 
 for all multi-indices $\alpha $, 
there exists  $C_\alpha >0$ satisfying 
$$
\left|\partial^\alpha_x V(t,x)\right| \le C_\alpha (1+|x|)^{2 -|\alpha |}
$$
for all $(t,x)\in \re \times \re^n$. 
\end{assumption}
\par
We fix $\varphi \in \calS \backslash \{0\}$. 
For $f\in \calS' (\re^n)$, the wave packet transform 
$W_{\varphi}f(x,\xi )$ is defined by 
\begin{equation}
\label{def-wp}
 W_{\varphi}f(x,\xi ) = \int \overline{\varphi (y-x)}f(y)e^{-iy\xi}dy. 
\end{equation}
In the former paper \cite{K-K-I-2} by M.~Kobsyashi, S.~Ito and the author, we give a representation of solutions 
to \eqref{LS} via wave packet transform which is the following: 
\begin{multline}
\label{Int-eq-Sch}
 W_{\varphi (t)}u(t,x,\xi ) =\\
e^{-i\int_{s}^{t}\{\frac{1}{2}|\xi (\tau ;t,x,\xi )|^2+
\widetilde{V}(\tau ,x(\tau ;t,x,\xi))\}ds}
W_{\varphi_0}u_0(x(s;t,x,\xi),\xi (s;t,x,\xi))\\
-i\int_{s }^{t}
e^{-i\int_{\tau}^{t}\{\frac{1}{2}|\xi
 (\tau_1;t,x,\xi)|^2+\widetilde{V}(\tau_1,x(\tau_1;t,x,\xi))\}d\tau_1}\\
\times \int_{\re^n_y} 
R(\tau,x(\tau ;t,x,\xi),y)u(t,y) e^{-iy\xi(\tau;t,x,\xi )}dy d\tau ,
\end{multline}
where $\varphi (t,x) = e^{it\triangle /2}\varphi (x)$ with 
$\varphi \in {\mathcal S}\backslash \{0\}$, 
$\widetilde{V}(t,x) = V(t,x)- \nabla V(t,x)\cdot x$, 
$$
R(t,x,y)=\sum_{|\alpha |=2}
\frac{2}{\alpha !}
\int_{0}^{1} V_{\alpha}(t,x+ \theta (y-x))(1-\theta )d\theta (y-x)^\alpha
$$
with $V_{\alpha}(t,x,y)=
\int_{0}^{1}\partial^\alpha V(t,x+\theta
 (y-x))(1-\theta)d\theta$ and
$x(s;t,x,\xi)$ and $\xi (s;t,x,\xi)$ are the solutions of 
 the associated Hamilton equations to \eqref{LS}: 
\begin{equation}
 \begin{cases}
  \dot{x}(s)&= \xi (s), \ x(t)=x, \\
 \dot{\xi}(s)&= -\nabla_x V(s,x(s)), \ \xi (t)= \xi. 
 \end{cases}
\label{clasical-orbit}
\end{equation}
The first term of the above representation is the wave packet transform
of the initial function $u_0$ with the solutions of the Hamilton
equations and has all the information of the initial value problem
\eqref{LS}.  The aim of this paper is to reconstruct the solution of
\eqref{LS} by using only the first term of the above representation.
%Our reconstruction would be useful not only for theoretical consideration but 
%also for numerical analysis since the first term is simple. 
\par
%The outline is the follwing: 
We define the approximate solution $\calU (t,s; \varphi , V)$ made by the first term from the time $s$ to $t$ as 
\begin{multline}
 \calU (t,s; \varphi , V )f 
 = 
(2\pi)^{-n} \\
\times W_{\varphi (t)}^* \left [
e^{-i\int_{s}^{t}\{\frac{1}{2}|\xi (\tau ;t,x,\xi )|^2+
\widetilde{V}(s,x(\tau ;t,x,\xi))\}d\tau }
W_{\varphi}f(x(s;t,x,\xi),\xi (s;t,x,\xi))\right] , 
\end{multline}
where $W_{\psi}^*$ is the adjoint of $W_{\psi}$ defined by 
$$
W_{\psi}^* F(x) = \int_{\re^n}\int_{\re^n}\psi (x - y) F(y, \xi )e^{ix\xi}dy d\xi
$$
for a function $F(\cdot, \cdot)$ on $\re^n \times \re^n$ with 
 $\varphi \in \calS (\re^n)\backslash \{ 0\}$. 
$\Delta$ be a partition of the interval $[0,T]$ as $t_0=0<t_1<\cdots <t_N=T$ and 
$|\Delta |=\max_{1\le j\le n}(t_j-t_{j-1})$. 
Let $U (t,s)$ be the propagator for \eqref{LS} which maps the solutions at the time $s$ to the ones of the time $t$ and we put $\psi_\lambda (x)= \lambda^{-n/4}\psi (\lambda^{1/2}x)$. 

% then we have 
%\begin{equation}
% \calU (0,t_0) = \lim_{N\to \infty}\prod_{j=1}^{N} \calW (j\Delta_N, (j-1)\Delta_{N}; \varphi_{\Delta_N}, V)
%\end{equation}
%in $B(L^2, L^2)$, where $\varphi_{\Delta_N} = \Delta_N^{-n/2}\varphi (\Delta_N^{-1/2}x)$. 
\begin{theorem}
\label{main-theorem}
 \begin{equation}
 U (T,0) = \lim_{|\Delta |\to 0}\prod_{j=1}^{N} \calU (t_j, t_{j-1}; \psi_{|\Delta |}, V)\label{164823_27Jun25}
\end{equation}
in $B(L^2, L^2)$, where $B(L^2,L^2)$ is the Banach space of all bounded linear operators from 
$L^2(\re^n)$ to $L^2(\re^n)$. 
\end{theorem}
If we devide the interval $[0,T]$ into small intervals with equal length as 
$t_j =jT/N$  for $ j=1, \ldots , N$, we have the following estimate. 
\begin{corollary}
\label{main-lemmaX}
Putting the length of each small interval 
$\delta_N = T/N$, we have 
\begin{equation}
 \left\Vert U(T,0) -\prod_{j=1}^{N} \calU (j\delta_N, (j-1)\delta_N; \psi_{\delta_N}, V)
 \right\Vert_{B(L^2,L^2)}= O(N^{-1})\label{061807_20Dec26}
\end{equation}
as $N\to \infty$, where $B(L^2,L^2)$ is the operator norm from $L^2(\re^n)$ to $L^2(\re^n)$.  
\end{corollary}
\par
%This kind of construction of solution is made firstly by R. Feynman's path integral method. Although Feynman's construction is very useful for theoretical consideration on quantum physics, it did not have its mathematical justification at first. Now we have several justification such as ....
%Here we intruduce D. Fujiwara's justification. 
%
%
This paper is organized as follows. In Section 2, we briefly introduce wave pocket transform. In Section 3, we recall the representation of solutions via wave packet transform, which is introduced in \cite{K-K-I-5}. In Section 4, we estimate the difference between the solution operator and the approximate operator. In Section 5, we give proofs of Theorem \ref{main-theorem} and Corollary \ref{main-lemmaX}.  

%%%%%
%
%
% 
%%%%%
\section{Wave packet transform} 
The Wave packet transform $W_{\varphi}f(x,\xi)$
of $f\in \calS '(\re^n)$ with basic wave packet $\varphi\in \calS \backslash \{0\}$ is defined as \eqref{def-wp} by A.C\'ordoba and C. Fefferman in \cite{C-F-1}. 
Wave packet transform maps functions of $x$ in $\re^n$ to functions of $(x,\xi )$ in $\re^{2n}$, that is, 
 Wave pocket transform considers functions in basic space and the space transformed by Fourier transform simultaniouly, the same notion as which is seen 
in the theory of Fourier-Bros-Iagolnitzer transform \cite{Gerard-1} and 
in the theory of short time Fourier transform \cite{Grochenig-1}.     
\par
It is known that $W_{\varphi}f(x,\xi )$ is in $C^\infty (\re^n\times\re^n)$ and 
has polynomial order of $(x,\xi) $. 
$W_{\varphi}^*$ is the inverse of $W_{\varphi}$ up to $(2\pi)^n\Vert \varphi \Vert_{L^2}^2$, that is, 
\begin{equation}
 W^*_{\varphi}W_{\varphi}f = (2\pi)^n\Vert \varphi \Vert_{L^2}^2f
\end{equation}
is valid for $f \in \calS' (\re^n)$.  
\begin{proposition}
\label{135000_19Dec26}
For $\varphi \in \calS (\re^n)$ with $\Vert \varphi \Vert_{L^2(\re^n)}=1$, 
we have
\begin{equation}
 \Vert W_{\varphi}f(\cdot,\cdot )\Vert_{L^2(\re^n\times \re^n)}
= (2\pi )^{n/2}\Vert f\Vert_{L^2(\re^n)}
\text{ for }
f\in L^2(\re^n ),
\end{equation}
and
\begin{equation}
 \Vert W^*_{\varphi}F(\cdot )\Vert_{L^2(\re^n )}
\le (2\pi )^{n/2} \Vert F(\cdot )\Vert_{L^2(\re^{2n})}
\text{ for }
F\in L^2(\re^{2n} ). 
\end{equation}
\end{proposition}
(Proof.)
\par
By Plancherel's theorem, we have 
\begin{align*}
 \Vert W_{\varphi}f(\cdot,\cdot )\Vert_{L^2(\re^n\times \re^n)} 
&= (2\pi )^{n/2}\Vert \overline{\varphi (y-x)}f(y) \Vert_{L^2(\re^n_x\times \re^n_y)}\\
&= (2\pi )^{n/2}\Vert \varphi \Vert_{L^2(\re^n)} \, 
\Vert f \Vert_{L^2(\re^n)},  
\end{align*}
which completes the former part of the proposition. 
Using the former part, we have 
\begin{align*}
 \Vert W^*_{\varphi}F(\cdot )\Vert_{L^2(\re^n )} 
&= 
\sup_{\substack{f\in L^2(\re^n)\\\Vert f\Vert_{L^2}=1}}|(W^*_{\varphi}F, f)|\\
&=
\sup_{\substack{f\in L^2(\re^n)\\\Vert f\Vert_{L^2}=1}}|(F, W_{\varphi}f)|\\
&\le \sup_{\substack{G\in L^2(\re^{2n})\\\Vert G\Vert_{L^2(\re^{2n})}=1}}
(2\pi)^{n/2}|(F, G)|\\
&=\Vert F\Vert_{L^2(\re^{2n})}, 
\end{align*} 
whivh completes the proof. \qed
\section{Representation of solutions via wave packet transform}
In this section, we briefly introduce the representation of solutions to 
Schr\"odinger equations via wave packet transform given in \cite{K-K-I-2}. 
The idea used in \cite{K-K-I-2} is to use a solution to the free Schr\"odinger 
equation as a basic wave packet $\varphi$ in \eqref{def-wp}. 
If $\varphi (t,x) = e^{i\triangle t/2}\varphi $ with $\varphi \in \calS \backslash \{0 \} $, we have 
\begin{equation}
 W_{\varphi (t)}[(i \partial_t +\frac{1}{2}\triangle )u](x, \xi ) = 
(i\partial_t + i \xi \cdot \nabla_x - \frac{1}{2}|\xi |^2)W_{\varphi (t)}[u(t)](x, \xi ) .\label{102755_27Nov19} 
\end{equation}
Using Taylor expansion for $V(t,y) = V(t,x + (y-x))$ around $x$, 
we have 
\begin{multline}
 W_{\varphi (t)}[Vu(t)](x,\xi ) = 
(V(t,x)- \nabla V(t,x)\cdot x+ i \nabla V(t,x)\cdot \nabla_x) W_{\varphi (t)}[u(t)](x,\xi ) \\
+ \int \overline{\varphi (t,y-x)}R(t,x,y)u(t,y)e^{-y\xi}dy,\label{102816_27Nov19} 
\end{multline}
where 
$
R(t,x,y)= \sum_{|\alpha |=2}\frac{2}{\alpha !}
\int_{0}^{1}\partial_x^\alpha V(t,x+ \theta (y-x))(1-\theta )d\theta (y-x)^\alpha
$. Hence wave packet transform with $\varphi (t,x)$ tranforms \eqref{LS} to 
\begin{multline}
 (i\partial_t + i \xi \cdot \nabla_x -i \nabla V(t,x)\cdot \nabla- \frac{1}{2}|\xi |^2-\widetilde{V}(t,x))W_{\varphi (t)}[u(t)]( x, \xi ) \\
= \int \overline{\varphi (t,y-x)}R(t,x,y)u(t,y)e^{-y\xi}dy,\label{104046_27Nov19} 
\end{multline}
For abbreviation, we write $W_{\varphi (t)}u(t,x,\xi )$ as 
where $\widetilde{V}(t,x)= V(t,x)-\nabla V(t,x)\cdot x$. 

$W_{\varphi (t)}[u(t, \cdot )](x, \xi )$ in the following. 
We note that the characteristic curve of the equation \eqref{104046_27Nov19}
is the associate classical orbit defined by \eqref{clasical-orbit}. 
By applying  the method of characteristic curve to \eqref{104046_27Nov19} 
with initial condition $W_{\varphi (t)}u(0,t,\xi )= W_{\varphi}u_0(t,\xi) $, 
we have \eqref{Int-eq-Sch} with \eqref{clasical-orbit}. 
\section{Estimate of the approximation operator}
In this section, we estimate the difference between the approximation operator $\calU (t,s)$ 
which is defined in Section 1 and 
the evolution operator $U(t,s)$ for (\ref{LS}). 
Since $W_{\varphi (t)}^* W_{\varphi (t)}= I$ on $L^2(\re^n)$ with $\Vert \varphi\Vert_{L^2}=1$ we have by the representation of solutions via wave packet transform \eqref{Int-eq-Sch}
\begin{equation}
U(t,s)f - \calU (t,s;\varphi, V)f =
W_{\varphi (t)}^* \left[  \int_s^t \int \overline{\varphi_{|\Delta |} (\tau ,y-x)}R_2(\tau ,x,y)u(\tau ,y)e^{-iy\xi}dy\, d\tau \right] ,\label{165209_27Jun25}
\end{equation}
where 
$
R_2(t,x,y)= \sum_{|\alpha |=2}\frac{2}{\alpha !}
\int_{0}^{1}\partial_x^\alpha V(t,x+ \theta (y-x))(1-\theta )d\theta (y-x)^\alpha
$, from which we have the following lemma. 
\begin{lemma} 
\label{lemma4-1}
Let $t$ and $s$ be real numbers with $0\le s<t$
then we have with a positive parameter $\lambda $
\begin{equation}
 \Vert \calU (t,s;\varphi_\lambda ,V)f - U(t,s)f\Vert_{L^2(\re^n)}
\le C (t-s)\max (\lambda ,t-s, \lambda^{-1}(t-s)^2), 
\end{equation}
 for $f\in L^2(\re^n)$. 
\end{lemma}
(Proof of Lemma \ref{lemma4-1})
\par
From \eqref{165209_27Jun25}, we have by Proposition \ref{135000_19Dec26}
 \begin{align*}
  &\Vert U(t,s)f - \calU (t,s;\varphi_{\lambda}, V) \Vert_{L^2(\re^n)}\\
& = \left\Vert 
W_{\varphi (t)}^* \left[  \int_s^t \int \overline{\varphi_{\lambda} (\tau ,y-x)}R_2(\tau ,x,y)u(\tau ,y)e^{-iy\xi}dy\, d\tau\right]
\right\Vert_{L^2(\re ^n)}  \\
&\le \left\Vert \int_s^t \int \overline{\varphi_{\lambda} (\tau ,y-x)}R_2(\tau ,x,y)u(\tau ,y)e^{-iy\xi}dy\, d\tau
\right\Vert_{L^2(\re^{2n})}\\
&\le \sum_{|\alpha |=2}\frac{2}{\alpha !}  
\int_s^t \left\Vert \overline{\varphi_{\lambda} (\tau ,y-x)}
\int_{0}^{1}\partial_x^\alpha V(t,x+ \theta (y-x))(1-\theta )d\theta (y-x)^\alpha
u(\tau,y)\right\Vert_{L^2(\re^{n}_x \times \re^n_y)} d\tau . 
\end{align*}
Since $x  e^{\frac{it}{2}\triangle}=e^{\frac{it}{2}\triangle}(x-it\nabla )$, we have with $x^\alpha =x_jx_k$
 \begin{equation}
 x^{\alpha} \varphi_{\lambda}(t, x)
= x^{\alpha} e^{\frac{it}{2}\triangle}\varphi_{\lambda}
=e^{\frac{it}{2}\triangle}(x-it\nabla )^{\alpha}\varphi_{\lambda}
=e^{\frac{it}{2}\triangle}(x-it\nabla )^{\alpha}\varphi_{\lambda}.
\end{equation}
Since $(x-it\nabla )^\alpha = x^\alpha -it x_j \partial_k -itx_k \partial_j -it\delta_{jk}+t^2\partial^\alpha $, we have 
\begin{equation}
 (y-x)^{\alpha}\varphi_{\lambda}(t, y-x)
=
e^{\frac{it}{2}\triangle}
\left[\lambda^{-1} (x^\alpha \varphi )_{\lambda}
-i t (x_j\partial_k\varphi +x_k \partial_j\varphi  +\delta_{jk}\varphi)_{\lambda}
+t^2 \lambda (\partial^\alpha \varphi )_{\lambda } 
\right], 
\end{equation}
which completes the proof from the fact that $\partial_x ^\alpha V(t,x)$ is bounded for $|\alpha |=2$.  

%%%%%%%%%%%
%
%
%
%%%%%%%%%%%%%%%%%%
\section{Proofs of Theorem \ref{main-theorem} and Corollary \ref{main-lemmaX}}
(Proof of Theorem \ref{main-theorem})
\par
For abbreviation, we write $\Vert \cdot \Vert$ as $\Vert \cdot \Vert_{B(L^2(\re^n),L^2(\re^n))}$ in the proof. 
If $t-s \le |\Delta |$, we have from Lemma \ref{lemma4-1}
\begin{equation}
 \Vert \calU (t,s;\varphi_{|\Delta |} ,V) - U(t,s)\Vert
\le C (t-s)|\Delta |.\label{164029_20Dec26} 
\end{equation}
Proposition \ref{135000_19Dec26} shows that
\begin{align*}
&\Vert \calU (t,s; \varphi_\lambda , V )f\Vert_{L^2(\re^n)}\\
 =& 
\left\Vert 
(2\pi)^{-n} W_{\varphi (t)}^* \left [
e^{-i\int_{s}^{t}\{\frac{1}{2}|\xi (\tau ;t,x,\xi )|^2+
\widetilde{V}(s,x(\tau ;t,x,\xi))\}d\tau }
W_{\varphi_\lambda}f(x(s;t,x,\xi),\xi (s;t,x,\xi))\right]
\right\Vert_{L^2(\re^n)} \\
\le & 
(2\pi)^{-n/2}\Vert 
W_{\varphi_\lambda}f(x(s;t,x,\xi),\xi (s;t,x,\xi))
 \Vert_{L^{2}(\re^{2n})} \\
&=(2\pi)^{-n/2}\Vert 
W_{\varphi_\lambda}f(x,\xi)
\Vert_{L^2(\re^{2n})} \\
&=\Vert f\Vert_{L^2{(\re^n)}},
\end{align*}
from which we have 
$\Vert \calU (t, s;\varphi_{\lambda} ,V)\Vert \le C$ for all $s\le t$ and $\lambda >0$.
This estimate \eqref{164029_20Dec26} and unitarity of $U(t,s)$ show that 
%Hence we have from $\Vert U(t,s)\Vert =1$ for all $t,s\in\re$
\begin{align*}
&\Vert 
U(T,0)-\prod_{j=1}^N \calU (t_j, t_{j-1};\varphi_{|\Delta |} ,V)
 \Vert  
\\
&\le 
\sum_{k=1}^{N}
\Vert U(T,t_{N-k})
\left(
U(t_{N-k},t_{N-k-1}) -\calU (t_{N-k},t_{N-k-1};\varphi_{|\Delta |}, V)
\right)
\prod_{j=1}^{k-1}
\calU (t_{j},t_{j-1};\varphi_{|\Delta |}, V)
\Vert
\\
&\le 
\sum_{k=1}^{N}
\left\Vert \left(
U(t_{N-k},t_{N-k-1}) -\calU (t_{N-k},t_{N-k-1};\varphi_{|\Delta |}, V)
\right)
\prod_{j=1}^{k-1}
\calU (t_{j},t_{j-1};\varphi_{|\Delta |}, V)
\right\Vert
\\
&\le \sum_{k=1}^{N}
C(t_k-t_{k-1})|\Delta |
\left\Vert 
\prod_{j=1}^{k-1}
\calU (t_{j},t_{j-1};\varphi_ {|\Delta |}, V)
\right\Vert\\
&\le \sum_{k=1}^{N}
C(t_k-t_{k-1})|\Delta |
\prod_{j=1}^{k-1}
\left\Vert\calU (t_{j},t_{j-1};\varphi_ {|\Delta |}, V)
\right\Vert\\
&\le \sum_{k=1}^{N}
C(t_k-t_{k-1}) |\Delta |
= CT|\Delta |, 
\end{align*}
which completes the proof. 
\qed
\par
(Proof of Corollary \ref{main-lemmaX})
\par
If we take the length of the intervals $\delta_N = T/N$ in Theorem \ref{main-theorem}, then we have $|\Delta =T/N$, which completes the proof. \qed
%%%%%%%%%%%%%%%%%%%%%%%%%%%%%%%%%%%%%%%%%%%%%%%%%%
%
% REFERENCES
%
%%%%%%%%%%%%%%%%%%%%%%%%%%%%%%%%%%%%%%%%%%%%%%%%%%

\end{document}